\documentclass[11pt]{amsart}
\usepackage{amsfonts}
\usepackage{amssymb}
\usepackage{graphicx}
\usepackage{lipsum} 
\usepackage[title]{appendix}
\usepackage{amsmath}
\usepackage{mathrsfs}
\usepackage{hyperref}
\usepackage{comment}
\usepackage{verbatim} 
\usepackage{xcolor}
\usepackage{cancel}
\usepackage{ulem} 
\usepackage{anysize}
\usepackage{float}
\usepackage{fancyhdr}
\usepackage{stackrel}
\usepackage{pst-all,pstricks}
\usepackage{booktabs}
\usepackage[dvipsnames,svgnames]{xcolor}
\usepackage{dsfont}
\usepackage[foot]{amsaddr}
\usepackage{lineno}
\usepackage[T1]{fontenc}
\usepackage[letterpaper]{geometry}
\DeclareGraphicsExtensions{.bmp,.png,.pdf,.jpg}
\makeatletter

\usepackage{psfrag}
\usepackage{amsthm}
\usepackage{wrapfig}

\usepackage{color}\definecolor{Red}{cmyk}{0,1,1,0}

\numberwithin{equation}{section}

\usepackage{tikz, tkz-euclide}
\usetikzlibrary{calc}
\usetikzlibrary{decorations.markings}
\usetikzlibrary{fit,decorations.pathmorphing,calc}

\usepackage{bbm}
\definecolor{darkcyan}{rgb}{0.0, 0.55, 0.55}
\newtheorem{teo}{Theorem}

\newtheorem{Lema}{Lemma}
\newtheorem{prop}{Proposition}
\newtheorem{remark}{Remark}
\newtheorem{exam}{Example}
\newtheorem{defi}{Definition}

\newtheorem{obs}{Observation}

\newcommand{\Per}{\operatorname{Per}}

\newcommand{\erg}{\operatorname{erg}}
\newcommand{\N}{\mathbb{N}}

\newcommand{\calf}{\mathcal F}
\newcommand{\calm}{\mathcal M}

\def\Var{\mathop{\textrm{\rm Var}}\nolimits}

\def\calf{\mathcal{F}}

\def\calm{\mathcal{M}}

\let\k=k

\title[Existence  and localization of maximizing measures for almost additive potentials]{Existence and localization of maximizing measures for almost additive potentials on transitive countable Markov shifts}

\author{Jorge Littin Curinao}
\address{Universidad Católica del Norte, Departamento de Matemáticas,  Angamos 0610, Antofagasta-Chile}
\email{jlittin@ucn.cl}

\author{Gerardo Corredor Rincón}
\address{Universidad de Las Américas, Facultad de Ingeniería y Negocios, República 71, Santiago de Chile - Chile}
\email{gcorredor@udla.cl}

\author{Elmer R. Beltrán} 
\address{Universidad Nacional de Trujillo, Departamento de Matemáticas,
OASIS Research Group, Av. Juan Pablo II s/n, Trujillo, Perú.} 
\email{ecalderonb@unitru.edu.pe}

\begin{document}

\begin{abstract}
   In this article, we establish the existence of maximizing measures for almost additive sequences of potentials satisfying the Bowen condition on a topologically transitive countable Markov shift.  Assuming that the first potential of the sequence is bounded from above and coercive, we show that there is a finite alphabet such that every maximizing measure is supported on the corresponding subshift, which is compact. When the sequence is additive, our results extend those of Bissacot and Freire \cite{rod}, with the Bowen condition in place of the summability of the variations. Whereas the recent paper of Freire and Gonschorowski \cite{FreireGonschorowski2026} provides existence under weaker regularity conditions, this work localizes the support of  maximizing measures, following a dynamical approach.
\end{abstract}
\maketitle
\section{Introduction}
Let $(X,T)$ be a dynamical system and let $\phi:X \to \mathbb{R}$ be a continuous function, called potential. A central problem in ergodic optimization is to establish the existence of $T$-invariant Borel probability measures that maximize  $\mu \mapsto \int \phi d\mu$ over the $T$-invariant Borel probability measures \cite{OJ2006,JENKINSON2019}.  

If $X$ is compact, the existence of maximizing measures follows directly from the weak$^*$ compactness of the space of $T$-invariant probability measures together with the weak$^*$ continuity of the map $\mu \mapsto \int \phi\, d\mu$ for continuous $\phi$. However, if $X$ is non-compact, the lack of compactness makes the  problem  more delicate to be solved, requiring  additional hypotheses or more precise arguments (see for instance \cite{7,8}).
In this article, we study ergodic optimization for almost additive sequences $\calf:=(\phi_n)_{n \geq 1}$ of potentials, satisfying a Bowen regularity  condition, on a countable Markov shift $\Sigma_A(\N_0)$. More precisely, we want to maximize
\begin{equation}\label{betadef}
 \alpha(\calf)=\sup _{\mu \in \mathcal{M}_{\sigma}\left(\Sigma_A(\N_0)\right)}  \lim_{n \to \infty}\int \frac{\phi_n}{n} d \mu.
\end{equation}
Assuming boundedness and a coercive condition on $\phi_1$, that is $\sup_{x \in \Sigma_A(\N_0)} \phi_1(x) <\infty$ and
$\lim_{j\to \infty}\sup\phi_1|_{[j]}=-\infty$ respectively, 
where $\sup\phi_1|_{[
j]}:=\sup\{\phi_1(x)\colon x\in[j]\}$, we prove that the supremum in \eqref{betadef} is attained by some measure $\mu \in \mathcal{M}_{\sigma}(\Sigma_A(\N_0))$. Although the existence statement also follows, under weaker assumptions, from the work of Freire and Gonschorowski \cite{FreireGonschorowski2026}, in order to make this work self-contained we provide a dynamical proof of existence via periodic orbits in Section \ref{sec:existence}. Our main contribution is Theorem \ref{teo-principal}, which localizes the support of every maximizing measure in a subshift over a finite alphabet. Our approach adapts the techniques of Bissacot and Freire \cite{rod}, with modifications in the aspects where the almost additive setting differs from the classical additive one.{ In the additive setting, maximizing measures have also been obtained via zero temperature limits, whose existence for summable Markov potentials on transitive countable Markov shifts was established by Beltrán et al. \cite{BELTRÁN_LITTIN_MALDONADO_VARGAS_2023} under suitable regularity assumptions.}  The problem of ergodic optimization for almost additive sequences on countable Markov shifts was previously considered by Iommi and Yayama \cite{Iommi2014}, who obtained maximizing measures as zero temperature limits of Gibbs states under the BIP property, whereas \cite{Mohammadpour03042025, zhang2026} are concerned with the compact case.

We also point out that, by a result of Cuneo \cite[Theorem~4.6 and Proposition~4.7]{Cuneo2020}, which holds on arbitrary topological spaces, there exists a continuous function $f\colon\Sigma_A(\N_0)\to\mathbb{R}$ such that $$\lim_{n\to\infty}\frac{1}{n}\sup_{x\in\Sigma_A(\N_0)}\lvert\phi_n(x)-S_nf(x)\rvert=0.$$ In particular, if $\phi_1 \in L^1(\mu)$ with $\mu\in\mathcal{M}_{\sigma}(\Sigma_A(\N_0))$, then $\lim_{n\to\infty}\int\frac{\phi_n}{n}d\mu=\int f\, d\mu$ (see Proposition 2.1 of \cite{LittinCorredorBeltran2026}), so the maximizing measures for $\calf$ are exactly the maximizing measures for $f$. However, in general $f$ is only known to be continuous, and it need not satisfy the Bowen condition; whether every almost additive sequence with the Bowen condition admits such an $f$ with $\sup_{n\geq 1}\sup_{x\in\Sigma_A(\N_0)}\lvert\phi_n(x)-S_nf(x)\rvert<\infty$ is an open question for non-compact spaces (see \cite[Section~4.2]{Cuneo2020} and the more recent work \cite{Livsictype}). Therefore, the results of \cite{rod} cannot be applied directly to $f$, and our proofs work with the sequence $\calf$ itself. 
While Cuneo's result provides an asymptotically
equivalent additive representation, it does not
address the existence or localization of maximizing
measures. These questions are addressed by
Theorem~\ref{teo-principal}, whose conclusions
also extend to the continuous additive
representatives of $\calf$, even without the
Bowen condition.
 When $\calf$ is additive, that is, $\phi_n=S_n\phi$ for some potential $\phi$, our Theorem \ref{teo-principal} recovers \cite[Theorem~1]{rod}, with the Bowen condition in place of the summability of the variations of $\phi$ assumed there.

\section{Preliminaries on Topological Markov Shifts}\label{Preliminaries}

Let $S$ be a countable set of symbols, and let
$A = (A(i,j))_{S\times S}$ be a \textit{transition matrix}, that is, a matrix with entries in $\{0,1\}$ indicating the  allowed transition between symbols, with the restriction that the matrix has no zero rows or zero columns. We also fix the index set $\mathbb{N}_0 := \mathbb{N} \cup \{0\}$. The \textit{countable Markov shift} is a discrete dynamical system $(\Sigma_A(S), \sigma)$, where $\Sigma_A(S)$ denotes the set of all \textit{admissible sequences} allowed by the matrix $A$, namely
$$
\Sigma_A(S) :=
\left\{
x = (x_0 x_1 x_2 \ldots) \in S^{\mathbb{N}_0} :
A(x_i, x_{i+1}) = 1 \text{ for all } i \ge 0
\right\}
$$
and the dynamics is given by the (left) \textit{shift map} $\sigma : \Sigma_A(S) \to \Sigma_A(S)$ defined by
$$
\sigma(x_0 x_1 x_2 \ldots) = x_1 x_2 x_3 \ldots .
$$
Given $n \geq 1$ and $x_0 x_1 \ldots x_{n-1} \in S^{n}$ fixed, we define the \textit{cylinder set} 
$$
[x_0 x_1 \ldots x_{n-1}]
:= 
\{\, y \in \Sigma_A(S): y_i = x_i,\ 0 \leq i \leq n-1 \,\}.
$$
If $[x_0 x_1 \ldots x_{n-1}] $ is non-empty, we say that $x_0 x_1 \ldots x_{n-1}$ is an \textit{admissible word} or \textit{admissible path} of length $n$. Given a pair $a, b$ in $S$ we say that a (possibly empty) word $w=w_{1} \ldots w_{k}$ \textit{connects $a$ to $b$} if the concatenation $awb$ is an admissible word. The space $\Sigma_A(S)$ is endowed with the topology generated by the collection of all cylinder sets. This topology is metrizable with respect to the distance $d(x,y)=2^{-k}$, where $k \geq 0$ denotes the first time that $x_i \neq y_i$.

We say that $\Sigma_A(S)$ is \textit{topologically transitive} if for every pair of symbols $a,b \in S$ there exists an admissible path connecting $a$ to $b$. Stronger forms of dynamic connectivity include \textit{topological mixing}, meaning that for every pair $a,b \in S$ there exists $N \in \mathbb{N}$ such that, for every $n \geq N$, there is an admissible path of length $n$ from $a$ to $b$, 
and the \textit{big images and preimages property (BIP)}, which requires the existence of a finite set of 
symbols $b_1,\ldots,b_N \in S$ such that, for every $a \in S$, there exist indices $1 \leq i,j \leq N$ satisfying $A(a,b_i) = A(b_j,a) = 1 .$ Whenever the alphabet is infinite, we assume without loss of generality $S=\mathbb{N}_0$. 

Throughout this work, we will  denote by $\mathcal{B}$ the smallest $\sigma$-algebra containing all the cylinder sets, that is, the Borel $\sigma$-algebra. The collection  of  probability measures will be denoted by  $\mathcal{M}^1(\Sigma_A(\N_0))$ and the $\sigma$-invariant probability measures by $\mathcal{M}^{1}_\sigma(\Sigma_A(\N_0))$ respectively, where
$$
\mathcal{M}_\sigma^{1}(\Sigma_A(\N_0))
:= \{\, \mu \in \mathcal{M}^1(\Sigma_A(\N_0)) : \mu(\sigma^{-1}(E)) = \mu(E) 
\text{ for all } E \in \mathcal{B} \,\}.
$$
Whenever is required, we regard $\mathcal{M}^1(\Sigma_A(\N_0))$ as a topological space endowed with the 
weak$^*$ topology. In this topology, a sequence $(\mu_n)_{n \geq 1}\subset\calm^1(\Sigma_A(\N_0))$ converges to a measure $\mu\in\calm^1(\Sigma_A(\N_0))$ if and only if
$$
\int f \, d\mu_n \;\longrightarrow\; \int f \, d\mu
\quad\text{for every bounded continuous function } f : \Sigma_A(\N_0)\to \mathbb{R}.
$$
Continuous functions $\phi \colon \Sigma_A(\N_0)\to \mathbb{R}$ defined on the countable Markov shift are called \textit{potentials}. 
For every $n \geq 1$,  we define the \textit{$n$-th Birkhoff sum} of $\phi$ as 
$
S_n\phi(x) := \sum_{i=0}^{n-1} \phi ( \sigma^i(x)),
$
and the \textit{$n$-th variation} of $\phi$ as
\begin{equation*}
  \Var_n(\phi) := 
  \sup\{\, |\phi(x)-\phi(y)| : x,y \in \Sigma_A(\N_0),\ x_i = y_i,\ 0 \le i \le n-1 \,\}.
\end{equation*}

We say that $\phi$ has {\it summable variations} if 
$\sum_{n= 1}^{\infty}\Var_n(\phi)<\infty$ and $\phi$ is said to be {\it coercive} if 
\begin{equation*}
\lim_{j\to \infty}\sup\left(\phi|_{[j]}\right)=-\infty,
\end{equation*}
where $\sup\left(\phi|_{[
j]}\right):=\sup\{\phi(x)\colon x\in[j]\}$ and \textit{bounded from above} if
    $
\sup_{x \in \Sigma_A(\N_0)} \phi(x)<\infty
    $.   A sequence of potentials $ \mathcal{F} = (\phi_n)_{n \geq 1} $ is called {\it almost additive} if there exists a constant $ C \geq 0 $ such that for every $ n, m \in \mathbb{N}$,  $ x \in \Sigma_A(\N_0) $, the next inequality holds
\begin{equation}\label{almost-additive}
\lvert \phi_{n+m}(x)-  \phi_{n}(x)-\phi_{m}(\sigma^n(x)) \rvert \leq C.
\end{equation}
 We  say that a sequence  $\calf$  of potentials  \textit{is Bowen}  if 
    $$\overline{V}:=\sup_{n\geq 1} \Var_n(\phi_n)<\infty.$$
This is an adaptation of the definition of Bowen sequence for additive sequences \cite[Definition 2.3]{iomi}.  Our main result in this work is the following.

\begin{teo}\label{teo-principal}
    Let $\Sigma_A(\N_0)$ be a topologically transitive countable Markov shift and let $\calf=(\phi_n)_{n\geq 1}$ be an almost additive sequence of potentials satisfying the Bowen condition, such that $\phi_1$ is bounded from above and coercive. Then, there exists a finite set $\mathcal{A}\subset\N_0$ such that the Markov shift  $\Sigma_{A}(\mathcal{A})\subseteq\Sigma_A(\N_0)$, formed by the admissible sequences with all their symbols in  $\mathcal{A}$, is topologically transitive and   
    $$
\alpha(\calf)=\sup_{\mu\in\mathcal{M}_{\sigma}(\Sigma_{A}(\mathcal{A}))}\lim_{n\to\infty}\int\frac{\phi_n}{n}\,d\mu.
$$
Furthermore, the supremum is attained. Consequently, a maximizing measure for $\mathcal{F}$ exists and is necessarily supported on the compact set $\Sigma_A(\mathcal{A})$.
\end{teo}

Notice that our main result can be extended to a wider class of sequences in the following manner: let $\mathcal F=(\phi_n)_{n\geq1}$ be an
almost-additive sequence satisfying the assumptions
of Theorem~\ref{teo-principal}. We define the
class of additive representatives of $\mathcal F$ by
\begin{equation}\label{claseR}
\mathscr R(\mathcal F)
=
\left\{
g\in C(\Sigma_A(\N_0)): 
\lim_{n\to\infty}
\frac1n\|\phi_n-S_ng\|_\infty=0
\right\}.    
\end{equation}
By Cuneo~\cite{Cuneo2020}, this class is nonempty.
Moreover, every $g\in\mathscr R(\mathcal F)$
satisfies
\[
\alpha((S_n g)_{n \geq 1})=\alpha(\mathcal F),
\qquad
\mathcal M_{\max}((S_n g)_{n \geq 1})=\mathcal M_{\max}(\mathcal F).
\]
Thus, the existence and localization results
established in Theorem~\ref{teo-principal}
extend to every potential in $\mathscr R(\mathcal F)$. In particular, every coercive Bowen potential
$f\in C(\Sigma_A(\N_0))$ belongs to
$\mathscr R((S_nf)_{n\geq1})$.
Since $(S_nf)_{n\geq1}$ satisfies the assumptions
of Theorem~\ref{teo-principal}, the existence
and localization of maximizing measures also hold for every potential in $\mathscr R((S_nf)_{n\geq1})$, even without the Bowen condition.


The proof of Theorem \ref{teo-principal} follows the strategy of Bissacot and Freire \cite{rod} and consists of three main steps. Section \ref{sec:existence} contains the first two steps, and Section \ref{sec:support} the third one. First, we reduce the optimization problem \eqref{betadef} to periodic orbits. More precisely, Proposition \ref{prop:ergodic} and Lemma \ref{lemaper} establish that $\alpha(\calf)$ can be  characterized as the supremum of $\beta(x)=\lim_{n\to\infty}\frac{\phi_n(x)}{n}$ over the periodic points $x$. Second, using the coercivity of $\phi_1$, in Lemma \ref{exchange-lemma} we fix two finite alphabets $\mathcal{A}_1\subseteq\mathcal{A}_2$, and we show that every periodic point $x\notin\Sigma_A(\mathcal{A}_2)$ with $\beta(x)$ close to $\alpha(\calf)$ can be replaced by a periodic point $z\in\Sigma_A(\mathcal{A}_2)$ with $\beta(z)>\beta(x)$. Since $\Sigma_A(\mathcal{A}_2) $ is compact, this gives a maximizing measure supported on $\Sigma_A(\mathcal{A}_2)$. Third, in Section \ref{sec:support}, we prove that every maximizing measure is supported on $\Sigma_A(\mathcal{A}_2)$: otherwise, a generic point of an ergodic maximizing measure visits a large symbol infinitely many times, and replacing these excursions by words in $\mathcal{A}_1$, together with a recurrence property of the sequence $(\phi_n(x))_{n\geq1}$ in the spirit of Atkinson's lemma \cite{Atkinson76} (Proposition \ref{AlmostAtkinson}), produces a periodic point $z$ with $\beta(z)>\alpha(\calf)$, which is impossible. Finally, in Section \ref{Examples:sec} we provide  examples on the renewal shift, which put in context the main results of this paper.

\section{Existence of maximizing measures}\label{sec:existence}
The set of $n$-periodic points of $\Sigma_A(\N_0)$,
that is, points $x$ satisfying $\sigma^n x=x$, is denoted
by $\Per_n(\sigma)$, and the set of all periodic points
by $\Per(\sigma):=\bigcup_{n\geq1}\Per_n(\sigma)$.
For $x\in\Per_m(\sigma)$, let
$\mu_x:=\frac1m\sum_{j=0}^{m-1}\delta_{\sigma^j(x)}$
be the invariant probability measure supported on its orbit.
We denote by $\mathcal M^1_{\sigma-\erg}(\Sigma_A(\N_0))$
and $\mathcal M^1_{\sigma-\Per}(\Sigma_A(\N_0))$
the sets of  $\sigma$-invariant ergodic probability measures and
$\sigma$-invariant probability measures supported on periodic orbits,
respectively. As in \cite[Lemma~1]{rod}, we  want to show that the optimization problem \eqref{betadef} can be reduced to the supremum over periodic measures, that is
\begin{equation}\label{periodic-dense}
\alpha(\calf)=\sup _{\mu \in \mathcal{M}^{1}_{\sigma-\erg}\left(\Sigma_A(\N_0)\right)} \lim_{n \to \infty}\int \frac{\phi_n}{n} d \mu=\sup _{\mu \in \mathcal{M}^{1}_{\sigma-\Per}\left(\Sigma_A(\N_0)\right)} \lim_{n \to \infty}\int \frac{\phi_n}{n} d \mu.
\end{equation}
In the compact setting a density argument is enough, because the map $\mu\mapsto\lim_{n \to \infty}\int \frac{\phi_n}{n} d \mu$ is continuous. However, if the space is non-compact, this map is not necessarily continuous, since $\phi_1$ is not bounded from below.  To solve this issue, the equivalence \eqref{periodic-dense} is established jointly from  Proposition \ref{prop:ergodic}, which reduces the problem to 
ergodic measures, and Lemma \ref{lemaper}, that proves that $\alpha{(\calf)}$ coincides with the supremum  of  $\beta(x)$ over periodic orbits,  introduced in Definition \ref{def-beta}. The  strategy follows \cite[Theorem~3.3]{Parthasarathy}, based on the approximation of ergodic measures by periodic ones by   "periodizing" orbit segments of generic points, with a cost controlled by the Bowen condition.  For every $\mu\in\mathcal M_\sigma^1(\Sigma_A(\N_0))$, we write
\[
\mathcal F_*(\mu)
:=
\lim_{n\to\infty}\frac{1}{n}
\int\phi_n\,d\mu,
\]
whenever the limit exists.

\begin{Lema}\label{lemma:prop2.1}
Let $(\Sigma_A(\N_0),\sigma)$ be a countable Markov shift, and let
$\mathcal F=(\phi_n)_{n\geq1}$ be an almost additive sequence
of potentials such that $\phi_1$ is bounded from above.
Then, for every $\mu\in\mathcal M_\sigma^1(\Sigma_A(\N_0))$,
the limit  $\mathcal F_*(\mu)$ exists in
$[-\infty,+\infty)$. Furthermore, $\phi_1\in L^1(\mu)$ if and only if
$\mathcal F_*(\mu)>-\infty$.
\end{Lema}
\begin{proof}
Let $\mu\in\mathcal M_\sigma^1(\Sigma_A(\N_0))$, and let $C>0$
be the almost additivity constant. If $\phi_1\in L^1(\mu)$,
{ Proposition~2.1 of \cite{LittinCorredorBeltran2026}}
ensures that $\mathcal F_*(\mu)$ exists and is finite. 
Conversely, if $\phi_1 \not \in L^1(\mu)$, since $\phi_1$ is bounded from above,
$\int\phi_1\,d\mu=-\infty$. By almost additivity
and the $\sigma$-invariance of $\mu$,
\[
\int\phi_n\,d\mu
\leq \int S_n\phi_1\,d\mu+(n-1)C
= -\infty
\]
for every $n\geq1$. Thus $\mathcal F_*(\mu)=-\infty$,
which completes the proof.
\end{proof}

\begin{prop}\label{prop:ergodic}
Let $(\Sigma_A(\N_0),\sigma)$ be a countable Markov shift,
and let $\mathcal F=(\phi_n)_{n\geq1}$ be an almost
additive sequence of potentials with $\phi_1$ bounded from above. Then 

\[
\alpha(\mathcal{F})
=
\sup_{\mu\in\mathcal M_{\sigma-\mathrm{erg}}^1(\Sigma_A(\N_0))}
\mathcal F_*(\mu).
\]

\end{prop}
\begin{proof}
We first show that restricting the supremum to ergodic
invariant probability measures does not change its value.
Thus, we only need to prove that
\[
\mathcal F_*(\mu)
\leq
\sup_{\nu\in\mathcal M_{\sigma-\mathrm{erg}}^1(\Sigma_A(\N_0))}
\mathcal F_*(\nu)
\]
for every $\mu\in\mathcal M_\sigma^1(\Sigma_A(\N_0))$. Fix such a measure $\mu$. If $\mathcal F_*(\mu)=-\infty$,
the inequality is immediate. We may therefore assume that
$\mathcal F_*(\mu)>-\infty$, which, by Lemma \ref{lemma:prop2.1},
implies $\phi_1\in L^1(\mu)$. Let $\tau_\mu$ denote the ergodic decomposition of $\mu$. Then
\[
\int_{\mathcal M_{\sigma-\mathrm{erg}}^1(\Sigma_A(\N_0))}
\left(\int |\phi_1|\,d\nu\right)
d\tau_\mu(\nu)
=
\int |\phi_1|\,d\mu<\infty.
\]
Hence $\phi_1\in L^1(\nu)$ for $\tau_\mu$-almost every
$\nu$. By  Lemma \ref{lemma:prop2.1},
\begin{equation}\label{equ:TCD-lim}
\lim_{n\to\infty}\frac{1}{n}\int\phi_n\,d\nu
=\mathcal F_*(\nu)\in\mathbb R    
\end{equation}
for $\tau_\mu$-almost every $\nu$. Moreover, almost additivity and invariance yield
\begin{equation}\label{equ:TCD-cota}
\left|\frac{1}{n}\int \phi_n\,d\nu\right|
\leq \int |\phi_1|\,d\nu+C,    
\end{equation}
where $C$ is an almost additivity constant.
Since the right-hand side of \eqref{equ:TCD-cota}
is $\tau_\mu$-integrable, it follows from
\eqref{equ:TCD-lim}, \eqref{equ:TCD-cota}, and
the dominated convergence theorem that
\[
\begin{aligned}
\mathcal F_*(\mu)
&=\lim_{n\to\infty}
\int_{\mathcal M_{\sigma-\mathrm{erg}}^1(\Sigma_A(\N_0))}
\left(\frac{1}{n}\int \phi_n\,d\nu\right)
d\tau_\mu(\nu)\\
&=\int_{\mathcal M_{\sigma-\mathrm{erg}}^1(\Sigma_A(\N_0))}
\mathcal F_*(\nu)\,d\tau_\mu(\nu)\\
&\leq
\sup_{\nu\in\mathcal M_{\sigma-\mathrm{erg}}^1(\Sigma_A(\N_0))}
\mathcal F_*(\nu).
\end{aligned}
\]
\end{proof}
\begin{defi}\label{def-beta}
Let $\mathcal F=(\phi_n)_{n\geq 1}$ be an almost additive
sequence of potentials on $\Sigma_A(\mathbb N_0)$.
For each $x\in\Sigma_A(\mathbb N_0)$ and $m\geq 1$, define
\[
\beta_m(x):=\frac{\phi_m(x)}{m}.
\]
We further set
\[
\beta(x):=\lim_{m\to\infty}\beta_m(x),
\]
whenever the limit exists.
\end{defi}

\begin{remark}
From now on, we shall use the notation 
$a = b \pm c$ to mean that $b - c \leq a \leq b + c$.
\end{remark}
\begin{Lema}\label{near-betam}
Let $\calf$ be an almost additive sequence of potentials and let $x \in \Per_m(\sigma)$. Then $\beta(x)$ exists, is $\sigma$-invariant and satisfies
$$\beta_m(x)=\beta(x)\pm \frac{C}{m}.$$
\end{Lema}
\begin{proof}
Let us consider the  sequence $(\widetilde{\phi}_n)_{n \geq 1}=(\phi_n+C)_{n \geq 1}$, which is sub-additive. In fact
\begin{equation}\label{equ:sub-additive}
\widetilde{\phi}_{n+m}(x)=\phi_{n+m}(x)+C\leq \phi_{n}(x)+\phi_{m} (\sigma^n (x))+2C= \widetilde{\phi}_n(x)+\widetilde{\phi}_m(\sigma^n(x)).    
\end{equation}
Since $\sigma^m x=x$, the sequence
$(\widetilde\phi_{mk}(x))_{k\geq1}$ is also sub-additive. Fekete's Lemma
\cite{feke} ensures the existence of
$\lim_{k\to\infty}\phi_{mk}(x)/(mk)$. Moreover, since $\sigma^{jm}(x)=x$ for every $j \geq 0$,  almost additive property yields
    \begin{equation}\label{part2}
\phi_{mk}(x)=\left(\sum_{j=0}^{k-1}\phi_{m}(\sigma^{jm}(x))\right)\pm (k-1)C=k\phi_{m}(x)\pm (k-1)C.
    \end{equation}
Dividing by $mk$ and letting  $k\to\infty$, we get
  \begin{equation*}
\lim_{k \to \infty}\frac{\phi_{mk}(x)}{mk}=\beta_m(x)\pm \frac{C}{m}.
    \end{equation*}
If $n \geq m$ is not a multiple of $m$, that is  $n=km+r$, where $k\geq1$ and $0< r<m$, we use the inequality
$$|\phi_{n}(x)-\phi_{km}(x)-\phi_{r}(\sigma^{km}(x))| \leq C$$ 
to deduce
\begin{equation}\label{compare-seqs}
\left|\phi_n(x)-\phi_{k m}(x)\right| \leq\lvert\phi_r(\sigma^{k m} (x))\rvert+C=\left|\phi_r(x)\right|+C \leq m \left(\max _{0 \leq  j < m}\left|\phi_1(\sigma^j(x))\right|+C\right),
\end{equation}
Dividing \eqref{compare-seqs} by $mk$ and using
$n/(mk)\to 1$ as $k\to\infty$, we obtain
\begin{equation*}
\lim_{n\to\infty}
\left|
\frac{\phi_n(x)}{n}
-\frac{\phi_{km}(x)}{km}
\right|=0,
\end{equation*}
Since $\lim_{k\to\infty}\phi_{km}(x)/(km)$ exists,
it follows that
\[
\beta(x)=\lim_{n\to\infty}\frac{\phi_n(x)}{n}
=\lim_{k\to\infty}\frac{\phi_{km}(x)}{km}.
\]
Finally, since $\sigma x\in\operatorname{Per}_m(\sigma)$,
almost additivity yields
\[
\left|\frac{\phi_{n+1}(x)}{n}
-\frac{\phi_n(\sigma( x))}{n}\right|
\leq\frac{|\phi_1(x)|+C}{n}.
\]
Letting $n\to\infty$, we obtain
$\beta(x)=\beta(\sigma (x))$, completing the proof.
\end{proof}
\begin{Lema}\label{L3-lemma}
Let $\mu\in\mathcal M_\sigma^1(\Sigma_A(\N_0))$
and let $\mathcal F=(\phi_n)_{n\geq1}$ be an almost additive sequence.
If $\phi_1\in L^1(\mu)$ and bounded from above, then
\[
\beta(x):=\lim_{n\to\infty}\frac{\phi_n(x)}{n}
\]
exists $\mu$-a.e., belongs to $L^1(\mu)$, is
$\sigma$-invariant $\mu$-a.e., and satisfies
\[
\mathcal F_*(\mu)
=\lim_{n\to\infty}\frac{1}{n}\int\phi_n\,d\mu
=\int\beta\,d\mu.
\]
Moreover, if $\mu\in\mathcal{M}^1_{\sigma-\mathrm{erg}}$, then
$\beta=\mathcal F_*(\mu)$ $\mu$-a.e.
\end{Lema}
\begin{proof}
The almost everywhere convergence follows from Kingman's
subadditive ergodic theorem, as applied in the proof of
{ Proposition 2.1 of \cite{LittinCorredorBeltran2026}.}
Since that proposition also establishes convergence in
$L^1(\mu)$, both limits coincide $\mu$-a.e.
Thus, $\beta\in L^1(\mu)$, is $\sigma$-invariant
$\mu$-a.e., and satisfies
$\mathcal F_*(\mu)=\int\beta\,d\mu$.
If $\mu$ is ergodic, then $\beta$ is constant
$\mu$-a.e., and hence $\beta=\mathcal F_*(\mu)$
$\mu$-a.e.
\end{proof}

 \begin{Lema}\label{lemaper}
Let $(\Sigma_A(\N_0),\sigma)$ be a topologically transitive countable Markov shift and let $\calf$ be an almost additive sequence of potentials satisfying the Bowen condition, such that $\phi_1$ is bounded from above. Then $|\alpha(\calf)|$ is finite and
     \begin{equation}\label{betaper}
   \alpha(\calf)=\sup_{x \in \Per(\sigma)}\beta(x).
\end{equation}
 \end{Lema}
 \begin{proof}

Since $\Sigma_A(\mathbb N_0)$ is topologically transitive, the set
$\operatorname{Per}(\sigma)$ is non-empty.
Given $x\in\operatorname{Per}_m(\sigma)$, let $\mu_x$ be
the invariant probability measure supported on its periodic orbit.
From Lemma \ref{near-betam} we know that $\beta(x)$ is $\sigma$-invariant, so
\begin{equation}\label{eqFbeta}
\mathcal F_*(\mu_x)=\lim_{n\to\infty}\int\frac{\phi_n}{n}\,d\mu_x=\frac1m\sum_{j=0}^{m-1}
\lim_{n\to\infty}\frac{\phi_n(\sigma^j(x))}{n}=\frac1m\sum_{j=0}^{m-1}\beta(\sigma^j(x))
=\beta(x),
\end{equation}
and moreover
\[
-\infty<\beta_m(x)-\frac{C}{m}
\leq\beta(x)\leq\alpha(\mathcal F).
\]
By applying the almost-additive property iteratively we get
\begin{equation}\label{iterada}
S_n\phi_1(x)-(n-1)C\leq \phi_n(x)\leq S_n\phi_1(x)+(n-1)C,\qquad x\in\Sigma_A(\N_0),\ n\geq 1.
\end{equation}
Since $\mu$ is $\sigma$-invariant, the inequality
\[
\frac1n\int\phi_n\,d\mu
\leq\int\phi_1\,d\mu+C
\leq\sup\phi_1+C<\infty
\]
applies for every $\mu\in\mathcal M_\sigma^1(\Sigma_A(\mathbb N_0))$
and $n\geq1$. Thus, $|\alpha(\mathcal F)|<\infty$. Therefore,
\begin{equation}\label{equ:periodic-lower-bound}
\sup_{x\in\operatorname{Per}(\sigma)}\beta(x)
\leq\alpha(\mathcal F).
\end{equation}
 
It is left to show that $\sup_{x \in \Per(\sigma)}\beta(x) \geq \alpha(\calf)$. Proposition \ref{prop:ergodic} implies that for every $\varepsilon>0$ fixed, there exists $\mu\in\mathcal{M}^1_{\sigma-\erg}(\Sigma_A(\N_0))$ such that $\lim_{n\to\infty}\int\frac{\phi_n}{n}\, d\mu\geq\alpha(\calf)-\varepsilon$. In particular, this limit is finite and Lemma \ref{lemma:prop2.1} implies that $\phi_1\in L^1(\mu)$. Fix $a\in S$ such that $\mu([a])>0$. By using the Poincar\'e recurrence theorem, we are able to find $y\in[a]$ such that $y_n=a$ for infinitely many  $n \geq 1$. Note that Lemma \ref{L3-lemma} implies
$$
\lim_{n \to \infty} \frac{\phi_n(y)}{n}=\lim_{n \to \infty}\int \frac{\phi_n}{n}d \mu
\geq \alpha(\calf)-\varepsilon.$$
We now choose $n$ large enough   with $y_n=a$, such that the word $y_0\ldots y_{n-1}$ is admissible and $A(y_{n-1},y_0)=A(y_{n-1},y_n)=1$, so $x_\varepsilon:=\overline{y_0y_1\ldots y_{n-1}}\in\Per_n(\sigma)$,  coincides with $y$ in its first $n$ coordinates. Combining Lemma \ref{near-betam} and the Bowen condition, for $n$ large enough it holds
$$
\beta(x_\varepsilon)\geq\beta_n(x_\varepsilon)-\frac{C}{n}=\frac{\phi_n(x_\varepsilon)-C}{n}\geq\frac{\phi_n(y)-\overline{V}-C}{n} \geq \alpha(\calf)-2\varepsilon-\frac{C+\overline{V}}{n}  \geq \alpha(\calf)-3\varepsilon.
$$
Therefore
\begin{equation}\label{inequ2}
\sup_{x \in \Per(\sigma)}\beta(x) \geq  \beta(x_\varepsilon) \geq \alpha(\calf)-3 \varepsilon
\end{equation}
for every $\varepsilon>0$.  The proof finishes by letting $\varepsilon \to 0^+$.
\end{proof}

The rest of this paper is focused on  the existence of a finite alphabet $\mathcal{A}$ such that
\begin{equation*}
\alpha(\calf)=\sup _{x \in \operatorname{Per}(\sigma) \cap \Sigma_A(\mathcal{A})} \beta(x) .
\end{equation*}   
\begin{defi}
    We say that $x \in \Sigma_A(\N_0)$ \textit{starts in $i$}  if $\min_{j \geq 0}x_j = i$.
\end{defi}


\begin{Lema}\label{startsI1}
     Let $j\in\N_0$ and let 
     \begin{equation}\label{Delta_j}
    \Delta(j):= \left.\sup \phi_1\right|_{\cup_{a \geq j}[a]}+C.
\end{equation}
     If $x$ starts in $i \geq j$, then $\beta_m(x)\leq \Delta(j)$ for every $m \geq 1$. Consequently $\beta(x) \leq \Delta(j)$ whenever $\beta(x)$ exists.
\end{Lema}
\begin{proof}
Since $x$ starts in $i \geq j$, from the almost additivity and the definition of $\beta_m(x)$ we have
\begin{equation}
    \beta_m(x)=\frac{1}{m}\phi_m(x) \leq \frac{1}{m}S_m \phi_1(x)+C \leq \left.\sup \phi_1\right|_{\cup_{a \geq j}[a]}+C=\Delta(j),
\end{equation}
uniformly on $m \geq 1$, so $\beta(x)=\lim_{m \to \infty}\beta_m(x)\leq \Delta(j)$. 
\end{proof}
\begin{remark}\label{remark3}
    Let $(\Sigma_A(\N_0),\sigma)$ be a topologically transitive countable Markov shift, and let us fix $\varepsilon>0$ and $\delta>0$. Since $\phi_1$ is coercive, there exists $I_1$ such that $\Delta(I_1)<\alpha(\calf)-\varepsilon$.  By Lemma \ref{startsI1}, if $x$ starts in $i\geq I_1$, then for every $m\geq 1$
    $$
\beta_m(x) \leq \Delta(I_1)<\alpha(\calf)-\varepsilon.
    $$
    The value of $I_1$ satisfying the above inequality will be kept fixed from now on. Once $I_1$ is fixed, starting from $\mathcal{I}_1=\{0,1,\cdots,I_1-1\}$, we can construct a topologically transitive Markov shift $\Sigma_A(\mathcal{A}_1)$, with alphabet $\mathcal{A}_1 \supseteq \mathcal{I}_1$, by adding the required symbols to connect every pair $i,j$ in $\mathcal{I}_1$:  for each such pair we fix a connecting word, namely $w_{ij}$,  of minimal length (the empty word is allowed if $A(i,j)=1$). Here $\mathcal{A}_1$ denotes the union of $\mathcal{I}_1$ with the set of symbols of these words.  The alphabet  $\mathcal{A}_1$ is guaranteed to be finite,  since the number of different pairs is bounded by $I_1^2$ and every pair $i,j$ in $\mathcal{I}_1$ can be connected by a word of finite length since $\Sigma_A(\N_0)$ is topologically transitive.

We will need later a second symbol $I_2 \geq I_1$ such that
\begin{equation}\label{Delta_I2}
    \Delta(I_2)= \left.\sup \phi_1\right|_{\cup_{a \geq I_2}[a]}+C< M_{\calf},
\end{equation}
with 
 \begin{equation}\label{defMF}
M_{\calf} := \min\left\{-(P_0-1)|\alpha(\calf)|-P_0 \left \lvert\min_{i\in\mathcal{A}_1}\inf \phi_1|_{[i]}-C\right \rvert-3C-\overline{V}-\delta,\ \alpha(\calf)-\varepsilon-\overline{V}-2C-\delta\right\},
\end{equation}
where
\begin{equation}\label{defP0}
P_0=\max _{a, b \in \mathcal{I}_1} \min \{|w| : w \textrm{ connects }a\textrm{ to }b\}
\end{equation}
  is finite, since $\Sigma_A(\N_0)$ is topologically transitive. Both terms in the minimum \eqref{defMF} appear later in Lemma \ref{exchange-lemma}, and they represent the cost of properly replacing segments outside $\Sigma_A\left(\mathcal{A}_1\right)$.
 We point out that $M_{\calf}$ is well-defined if $\calf$ is  Bowen. In fact, if $\Var_1(\phi_1)\leq\overline{V}$, for every $a\in S$ and every $y\in[a]$ we have
$$
\phi_1(y)-\overline{V}\leq\inf\phi_1|_{[a]}\leq\sup\phi_1|_{[a]}\leq\phi_1(y)+\overline{V}.
$$
In particular, $\inf\phi_1|_{[a]}$ is finite for every $a\in S$ fixed. 
 Once the choice of $I_2$ is made, the procedure of connecting pairs of symbols in $\mathcal{I}_2=\{0,1,\cdots,I_2-1\}$ can be repeated, by keeping the pairs already chosen for $\mathcal{I}_1$ above. This leads us to the construction of a new finite Markov shift $\Sigma_A(\mathcal{A}_2)\supseteq \Sigma_A(\mathcal{A}_1)$ with alphabet $\mathcal{A}_2 \supseteq \mathcal{A}_1$ satisfying $\Delta(j)\leq M_{\calf}$ if $j \notin \mathcal{A}_2$, since $j\notin\mathcal{A}_2$ implies $j\geq I_2$. 
\end{remark}
 Let us denote $(\widetilde{\phi}_n)_{n \geq 1}=(\phi_n+C)_{n \geq 1}$ and let us define
\begin{eqnarray}
    k(\ell,m|x)&=&\frac{\widetilde{\phi}_{m+1}( \sigma^{\ell}(x))}{m+1},\\
    k_r(\ell,m|x)&=&\frac{1}{r+2}\left[ \widetilde{\phi}_1 (\sigma^{\ell+m}(x)) +\widetilde{\phi}_{r+1}( \sigma^{\ell}(x))\right].\label{defkr} 
\end{eqnarray}
For every $0 \leq r \leq m-1$, and $\ell \geq 0$ the next inequality holds 
    \begin{equation}\label{kappas-rel}
        k(\ell,m|x) \leq \left(\frac{r+2}{m+1}\right)k_r(\ell,m|x)+\left(\frac{m-r-1}{m+1}\right)\widetilde{\beta}_{m-r-1}(\sigma^{\ell+r+1}(x)),
    \end{equation}
 with $\widetilde{\beta}_{m}(x)=\frac{\widetilde{\phi}_{m}(x)}{m}$. The last term in \eqref{kappas-rel} is understood to be $0$ when $r=m-1$. In fact, from the sub-additivity of $(\widetilde{\phi}_n)_{n \geq 1}$, we get
    \begin{eqnarray}
        \widetilde{\phi}_{m+1}( \sigma^{\ell}(x)) &\leq& \widetilde{\phi}_{r+1}( \sigma^{\ell}(x))+\widetilde{\phi}_{m-r-1}(\sigma^{\ell+r+1}(x))+\widetilde{\phi}_1 ( \sigma^{\ell+m}(x)) \nonumber\\
        &=&(r+2)k_r(\ell,m|x)+(m-r-1)\widetilde{\beta}_{m-r-1}( \sigma^{\ell+r+1}(x))\label{pre-ready},
    \end{eqnarray}
and equation \eqref{kappas-rel} is obtained dividing by $(m+1)$. 
    \begin{prop}\label{fact1}
  Let $(\Sigma_A(\N_0),\sigma)$ be a topologically transitive countable Markov shift. Let $x \in \Per_p(\sigma)$  such that ${\beta}(x) > \Delta(I_1)$ and $x \notin \Sigma_A(\mathcal{A}_2)$. Then, there is at least one word $x_{\ell} \ldots x_{\ell+m}$ appearing in $x$ such that 
\begin{itemize}
  \item[i).]  $k(\ell, m \mid x) \geq \widetilde{\beta}_p(x) \geq \beta(x)$; 
  \item[ii).] $x_{\ell}<I_{1}, x_{\ell+m} \geq I_{2}$; and
  \item[iii).] $x_{\ell+j}<I_{2}$ for all $j \in\{0, \ldots, m-1\}$.
\end{itemize}
\end{prop}
\begin{proof}
Since $\beta(x)>\Delta(I_1)$, Lemma \ref{startsI1} implies that  $x$ contains at least one symbol less than $I_1$, whereas $x \notin \Sigma_A(\mathcal{A}_2)$ means that $x$ has at least one symbol greater than or equal to $I_{2}$ (recall that $\mathcal{I}_2\subseteq\mathcal{A}_2$). This shows that there is at least one word appearing in $x$ satisfying ii) and iii). For each such word, we may take it to be the longest one satisfying these conditions (that is, it cannot be extended to the left keeping ii) and iii)), and in this sense let us call it a maximal word. 
The number of maximal words appearing in $x$ is finite since it is a periodic point. Also, if a symbol on $x$ is not on any of these maximal words, it must be greater than or equal to $I_{1}$, otherwise it would be possible to extend a maximal word. 

Thus, a period of $x$ is a concatenation of maximal and non-maximal words, that is, if $w_{0} \ldots w_{k}$ represents a period of $x$ (replacing $x$ by a convenient $\sigma^t(x)$ if necessary),  every  $w_{j}$,  $ 0 \leq j \leq k$, is either a maximal word or it has only symbols greater than or equal to $I_{1}$. Denoting $\ell_{j}$ to the length of $w_{j}$ and $s_j=\sum_{i=0}^{j-1}\ell_i$ (with $s_0=0$),  we get
$$
\frac{1}{p}\widetilde{\phi}_p(x)=\frac{1}{p}\widetilde{\phi}_p(\overline{w_0 w_1 \cdots w_k})\leq \frac{1}{p}\sum_{j=0}^{k}\widetilde{\phi}_{\ell_j}(\sigma^{s_j}(x))=\frac{1}{p}\sum_{j=0}^{k}\ell_j \widetilde{\beta}_{\ell_j}(\sigma^{s_j}(x)),
$$
leading, by Lemma \ref{near-betam}, to the inequality
\begin{equation}\label{ineqbetas}
\beta(x) \leq \widetilde{\beta}_p(x)  \leq \max _{0 \leq j \leq k}\widetilde{\beta}_{\ell_j}(\sigma^{s_j}(x)).
\end{equation}
For a non-maximal word, all of whose symbols are greater than or equal to $I_1$, the sub-additivity of $(\widetilde{\phi}_n)_{n\geq 1}$ gives (as in the proof of Lemma \ref{startsI1})
$$\widetilde{{\beta}}_{\ell_j}(\sigma^{s_j}(x)) = \frac{{{\phi}}_{\ell_j}(\sigma^{s_j}(x))+C}{\ell_j}\leq \Delta(I_1)< \beta(x)\leq \widetilde{\beta}_p(x),$$ 
so that the maximum cannot be in a non-maximal word. The proof finishes by choosing $x_{\ell} \ldots x_{\ell+m}:=w_{\bar{j}}$, with  $ w_{\overline{j}}$ the word where the maximum is attained in \eqref{ineqbetas}. 
\end{proof}

\begin{prop}\label{fact2}
    Let $x_\ell \cdots x_{\ell+m}$ be as in Proposition \ref{fact1}, and let $0 \leq r \leq m-1$ be the greatest integer such that $x_{\ell+r}<I_1$. Then
\begin{equation}\label{Idfact2}
k(\ell,m|x) \leq k_r(\ell,m|x).
\end{equation}
\end{prop}
\begin{proof}
    If $r=m-1$, then \eqref{Idfact2} is just \eqref{kappas-rel}. Otherwise, for every $ r+ \ell +1\leq i \leq m+\ell$  we have $x_i \geq I_1$, and from sub-additivity we have
    $
\widetilde{\phi}_{m-r-1}(\sigma^{\ell+r+1}(x)) \leq (m-r-1) \Delta(I_1)
    $, so $\widetilde{\beta}_{m-r-1}(\sigma^{\ell+r+1}(x)) \leq \Delta(I_1)$. From Proposition \ref{fact1}, we have  $\Delta(I_1) \leq \widetilde{\beta}_p(x) \leq k(\ell,m |x)$, 
     leading to the inequality $\widetilde{\beta}_{m-r-1}(\sigma^{\ell+r+1}(x)) \leq k(\ell,m|x)$. Replacing in Equation \eqref{kappas-rel}, we get
        \begin{equation}\label{kappas-rel2}
        k(\ell,m|x) \leq \left(\frac{r+2}{m+1}\right)k_r(\ell,m|x)+\left(\frac{m-r-1}{m+1}\right)k(\ell,m|x),
    \end{equation}
which is equivalent to \eqref{Idfact2}, finishing the proof.   
\end{proof}
\begin{Lema}\label{exchange-lemma}
  Let $(\Sigma_A(\N_0),\sigma)$ be a topologically transitive countable Markov shift. Let $x \in \Per(\sigma)$ be a periodic point  such that $x \notin \Sigma_A(\mathcal{A}_2)$ and $\beta(x) \geq \alpha(\calf)-\varepsilon$. Then, there is a periodic point $z \in \Per(\sigma) \cap \Sigma_A(\mathcal{A}_2)$ such that $\beta(z)>\beta(x)$.   
\end{Lema}
\begin{proof}
      Since $\beta(x)\geq\alpha(\calf)-\varepsilon>\Delta(I_1)$, from Proposition \ref{fact1} and Proposition \ref{fact2}  we have  ${\beta}(x) \leq k(\ell,m|x)\leq k_r(\ell,m|x)$, we only need to prove that $\beta(z) \geq k_r(\ell,m|x)+\delta_1$ for some $\delta_1>0$. Since $x_{\ell+m} \geq I_2$, we have $\widetilde{\phi}_1 ( \sigma^{\ell+m}(x)) \leq \Delta(I_2)$. Moreover, from the Bowen condition we get for every $z$ such that $z_i=x_{\ell+i}$, $0 \leq i \leq r$, the following
    $$
|\widetilde{\phi}_{r+1} ( \sigma^\ell(x)) - \widetilde{\phi}_{r+1}(z)| \leq \operatorname{Var}_{r+1}(\widetilde{\phi}_{r+1}) \leq \overline{V}. 
$$
    Recalling the definition of $k_r(\ell,m|x)$ in \eqref{defkr}, it holds that 
    $$
k_r(\ell, m|x)  \le \frac{1}{r+2} \left[ \Delta(I_2) + \Var_{r+1}(\widetilde{\phi}_{r+1}) + \widetilde{\phi}_{r+1}(z) \right]
$$
for some $z \in \Per(\sigma)$ satisfying $z=\overline{x_{\ell}x_{\ell+1}\cdots x_{\ell+r}w}$, where $w$ is a word that connects $x_{\ell+r}$ with $x_{\ell}$ (recall that $x_\ell<I_1$ and $x_{\ell+r}<I_1$) containing only symbols of $\mathcal{A}_1$ and its length $q$ satisfies $q\leq P_0$   (see its definition in  \eqref{defP0}). Since $x_{\ell},\ldots,x_{\ell+r}<I_2$ by Proposition \ref{fact1} iii), we have $z\in\Per(\sigma)\cap\Sigma_A(\mathcal{A}_2)$. The case \(q=0\) arises when \(x_{\ell+r}\) is directly connected to \(x_\ell\). Under this assumption, we use the inequality
$$
\frac{\widetilde{\phi}_{r+1}(z)}{r+1} = \frac{\phi_{r+1}(z) + C}{r+1} \le \beta(z) + \frac{2C}{r+1},
$$
and hence
\begin{eqnarray*}
k_r(\ell, m|x)  &\leq& \frac{1}{r+2} \left[ \Delta(I_2) + \operatorname{Var}_{r+1}(\widetilde{\phi}_{r+1}) + 2C \right] + \left( \frac{r+1}{r+2} \right) \beta(z) \\
&\leq&  \frac{1}{r+2}\left( \Delta(I_2) + \overline{V} + 2C \right)+\left( \frac{r+1}{r+2}\right)\beta(z)\\
&\leq& \frac{1}{r+2}\left( \alpha(\calf)-\varepsilon-\delta\right)+\left( \frac{r+1}{r+2}\right)\beta(z),
\end{eqnarray*}
since
\begin{equation}\label{cond1}
\Delta(I_2)+ \overline{V} + 2C \leq \alpha(\calf)-\varepsilon-\delta
\end{equation}
in view of \eqref{defMF}.   
On the other hand, Proposition \ref{fact1} and Proposition \ref{fact2} imply $k_r(\ell,m|x)\geq\beta(x)\geq\alpha(\calf)-\varepsilon$. This leads to the inequality
\begin{eqnarray*}
k_r(\ell, m|x)  &\leq&  \frac{1}{r+2}\left( k_r(\ell, m|x)-\delta\right)+\left( \frac{r+1}{r+2}\right)\beta(z),
\end{eqnarray*}
and consequently

$$
k_r(\ell, m|x) \leq \beta(z)-\delta_1,
$$
with $\delta_1=\frac{\delta}{r+1}$. If  $w=w_0 w_1 \cdots w_{q-1}$ is a non-empty word of length $ 1 \leq q \leq P_0$, then $z \in \Per(\sigma)$ has period $p:=r+q+1$ and the upper bound
    $$
k_r(\ell, m|x)  \leq \frac{1}{r+2} \left[ \Delta(I_2) +  \widetilde{\phi}_{r+1}( \sigma^{\ell}(x)) \right]
$$
applies with
$$
\widetilde{\phi}_{r+1}( \sigma^{\ell}(x) )\leq \widetilde{\phi}_{r+1} (z)+\Var_{r+1}(\widetilde{\phi}_{r+1}).
$$
From the almost additive property, we get
$
\phi_{q+r+1}(z) \geq \phi_{r+1}(z)+\phi_{q}( \sigma^{r+1}(z)) - C
$, leading to the inequality
\begin{eqnarray*}
\widetilde{\phi}_{r+1}( \sigma^{\ell}(x)) &\leq& \widetilde{\phi}_{r+1}(z)+\Var_{r+1}(\widetilde{\phi}_{r+1})\\
&\leq&  \phi_{r+q+1}(z)-\phi_{q}(  \sigma^{r+1}(z))+2C+\overline{V}.
\end{eqnarray*}
 Since $\phi_{r+q+1}(z)\leq(r+q+1)\beta(z)+C$ by Lemma \ref{near-betam}, we get
\begin{eqnarray}
k_r(\ell, m|x)  &\leq& \frac{1}{r+2} \left[ \Delta(I_2) +  \phi_{r+q+1}(z)-\phi_{q}( \sigma^{r+1}(z))+2C+\overline{V} \right]\nonumber\\
&\leq&\frac{1}{r+2} \left[ \Delta(I_2) +  (r+q+1)\beta(z)-\phi_{q}( \sigma^{r+1}(z))+3C+\overline{V} \right]\nonumber\\
&=&\beta(z)+\frac{1}{r+2} \left[ \Delta(I_2) +  (q-1)\beta(z)-\phi_{q}( \sigma^{r+1}(z))+3C+\overline{V} \right]\nonumber\\
&\leq& \beta(z)-\delta_1,
\end{eqnarray}
whenever $\delta_1=\frac{\delta}{r+2}$ and 
\begin{equation}\label{cond2}
\Delta(I_2) +  (q-1)\beta(z)-\phi_{q}( \sigma^{r+1}(z))+3C+\overline{V}\leq -\delta.
\end{equation} 
To prove this, observe that $\beta(z)\leq\alpha(\calf)\leq|\alpha(\calf)|$. Hence
$$
(q-1)\beta(z)\leq(q-1)|\alpha(\calf)|\leq(P_0-1)|\alpha(\calf)|.
$$
On the other hand
\begin{equation}\label{phiq}
\phi_{q}( \sigma^{r+1}(z)) \geq S_q \phi_1( \sigma^{r+1}(z))-(q-1)C \geq q \left (\min_{i\in\mathcal{A}_1} \inf \phi_1|_{[i]}-C\right) \geq -q\left \lvert\min_{i\in\mathcal{A}_1}\inf \phi_1|_{[i]}-C\right \rvert.
\end{equation}
Recalling that $q$ is uniformly bounded by $P_0$ defined in \eqref{defP0}, a sufficient condition for \eqref{cond2} is the following

\begin{eqnarray}
\Delta(I_2)&\leq&-(P_0-1)|\alpha(\calf)|-P_0 \left \lvert\min_{i\in\mathcal{A}_1}\inf \phi_1|_{[i]}-C\right \rvert-3C-\overline{V}-\delta,
\end{eqnarray}
which is guaranteed by \eqref{defMF}. Since the right hand side is independent of $r$ and $q$, in both cases we get $\beta(x)\leq k_r(\ell,m|x)\leq\beta(z)-\delta_1<\beta(z)$, and the proof is finished.
\end{proof}

Now we are able to prove the existence part of Theorem \ref{teo-principal}, with $\mathcal{A}:=\mathcal{A}_2$. According to the previous results, for every  periodic point $x_{\varepsilon}\notin\Sigma_A(\mathcal{A}_2)$ such that $\beta(x_{\varepsilon})>\alpha(\calf)-\varepsilon$, we can find another periodic point, namely $z_{\varepsilon}\in\Sigma_A(\mathcal{A}_2)$, satisfying $\beta(z_{\varepsilon})>\beta(x_{\varepsilon})$.  By Lemma \ref{lemaper}, there exists a sequence $(x_k)_{k \geq 1}\subset\Per(\sigma)$ such that $\lim_{k \to \infty}\beta(x_k)=\alpha(\calf)$, which can be assumed satisfying $\beta(x_k)\geq\alpha(\calf)-\varepsilon$ for every $k \geq 1$. Therefore, the sequence $(z_k)_{k \geq 1}$ given by $z_k=x_k$ if $x_k \in \Sigma_A\left(\mathcal{A}_2\right)$ and  $z_k$  the periodic point given by Lemma \ref{exchange-lemma} otherwise,  fulfills $\lim_{k \to \infty} \beta (z_k)=\alpha(\calf)$. In particular
$$
\alpha(\calf)=\sup_{x\in\Per(\sigma)\cap\Sigma_A(\mathcal{A}_2)}\beta(x).
$$

Since $\Sigma_{A}(\mathcal{A}_2)$ is compact, the sequence of periodic measures $(\mu_{z_k})_{k \geq 1}$ has an accumulation point $\mu$ in the weak$^*$ topology, which is a $\sigma$-invariant probability measure supported on $\Sigma_{A}(\mathcal{A}_2)$, which is maximizing. Indeed,   $(\int\widetilde{\phi}_n\,d\mu_{z_k})_{n \geq 1}$ is sub-additive by \eqref{equ:sub-additive}, so that  the $\sigma$-invariance of $\mu_{z_k}$, Fekete's Lemma \cite{feke} and equation \eqref{eqFbeta} give
$$
\beta(z_k)=\lim_{n \to \infty}\int\frac{\widetilde{\phi}_n}{n}d\mu_{z_k}=\inf_{n\geq1}\int\frac{\widetilde{\phi}_n}{n}d\mu_{z_k} \leq \int\frac{\widetilde{\phi}_n}{n}d\mu_{z_k}
$$
for every $n \geq 1$, $k \geq 1$. 
The integrals in the above inequality are well defined since $|\phi_1|$ is bounded on $\Sigma_{A}(\mathcal{A}_2)$, in particular  $\phi_1\in L^1(\mu)$. If $(\mu_{z_{k_j}})_{j \geq 1}$ is a subsequence that converges to $\mu$ in the weak$^\star$ topology, then
$$
\alpha(\calf)=\lim_{j \to \infty}\beta(z_{k_j}) \leq \lim_{j \to \infty}\int\frac{\widetilde{\phi}_n}{n}d\mu_{z_{k_j}}=\int\frac{\widetilde{\phi}_n}{n}d\mu
$$
for every $n \geq 1$. Thus, 
$$\alpha(\calf) \leq \inf_{n \geq 1}\int\frac{\widetilde{\phi}_n}{n}d\mu=\lim_{n \to \infty}\int \frac{\widetilde{\phi}_n}{n}d \mu =\mathcal F_*(\mu)$$
and therefore  $\mu$ is a maximizing measure supported on $\Sigma_{A}(\mathcal{A}_2)$.

\section{Maximizing measures are supported on a finite alphabet}\label{sec:support}

 Without loss of generality we can assume $\alpha(\calf)=0$. In fact, Lemma \ref{lemaper} guarantees that $\alpha(\calf)$ is finite, so   $(\phi_n-n\alpha(\calf))_{n\geq1}$ is a Bowen almost additive sequence with the same constant $C$, such that $\phi_1-\alpha(\calf)$ is bounded from above and coercive. Therefore, both sequences have the same maximizing measures and we may assume that $I_1$, $I_2$, $\mathcal{A}_1$, $\mathcal{A}_2$ are chosen as in  Remark \ref{remark3} for the normalized sequence. 

Let $\nu$ be a maximizing measure and suppose, by
contradiction, that $\nu(\Sigma_A(\mathcal{A}_2))<1$.
Let $\tau_\nu$ denote the ergodic decomposition of
$\nu$. By the argument in Proposition~\ref{prop:ergodic},
$\mathcal F_*(\omega)=\alpha(\mathcal F)$ for
$\tau_\nu$-almost every $\omega$.
Moreover,
\[
\nu(\Sigma_A(\mathcal{A}_2))
=\int \omega(\Sigma_A(\mathcal{A}_2))\,d\tau_\nu(\omega)<1.
\]
Hence, there exists an ergodic maximizing measure
$\omega$ such that
$\omega(\Sigma_A(\mathcal{A}_2))<1$, so we can suppose that $\nu$ is ergodic. Since $$\Sigma_A(\N_0)\setminus\Sigma_{A}(\mathcal{A}_2)=\bigcup_{k\geq0}\bigcup_{j\notin\mathcal{A}_2}\sigma^{-k}([j]),
$$ 
there exists a symbol $I \geq I_2$ with $\nu([I])>0$. Recall that $\phi_1\in L^1(\nu)$   and that 
$$
\nu \left( \left\{x \in \Sigma_A(\N_0): \lim_{m \to \infty}\beta_m(x) \neq 0\right\}\right)=0
$$
are necessary conditions to be a maximizing measure. As a consequence, we get 
$$\nu\left(x \in \Sigma_A(\N_0): x \textrm{ starts in } i \geq I_1 \right)=0,$$  otherwise Lemma \ref{startsI1}  gives $\beta(x)\leq\Delta(I_1)<0$, which is a contradiction. We point out that every word with positive mass appearing in $x$ must appear infinitely many times by the ergodic theorem. In particular, the symbol $I\geq I_2$ defined above and symbols less than $I_1$ appear infinitely many times in $x$, so we can assume $x_0<I_1$.

Let $i$ be the smallest integer such that $x_{i}=I$. Consider $b<i$ the greatest integer such that $x_{b}<I_{1}$,  $a>i$ the smallest integer such that $x_{a}<I_{1}$, and $w_{ba}$ the word that connects $x_b$ to $x_a$, that is,  the sequence  $w:=x_b w_{ba} x_a$  appears in $x$. From its definition, $w_{ba}$ contains only symbols greater than or equal to $I_{1}$,  and at least one symbol equal to $I \geq I_{2}$. Following the same steps as the previous sections, we can find  $\widetilde{w}_{ba}$, with symbols in $\mathcal{A}_1$ and length $\widetilde{q}\leq P_0$, such that  $\widetilde{w}=x_{b} \widetilde{w}_{ba} x_{a}$ is an admissible word ( $\widetilde{w}_{ba}$ is allowed to be empty, in which case we only consider $x_b x_a$).
If $m_{1}$ represents the size of the prefix of $x$ finishing precisely after the first appearance of $w_{ba}$ in the expression of $x$,  that is, $m_1=a$, we replace $w$ with $\widetilde{w}$. Following the same strategy  as Lemma \ref{exchange-lemma},  we get $x^{1}$ with a modified new prefix of size $\widetilde{m}_{1}=b+1+\widetilde{q}$ such that 
$$
\phi_{m_1}(x)\leq \phi_{\widetilde{m}_1}(x^1)-\delta_2 ,\qquad \delta_2:=2C+\delta. 
$$

Indeed, all the symbols of $w_{ba}$ are greater than or equal to $I_1$ and at least  one of them is $I\geq I_2$, the inequalities $\Delta(I_1)<0$, $\Delta(I)\leq\Delta(I_2)$ jointly with Equation \eqref{iterada} give
$$
\phi_{a-b-1}(\sigma^{b+1}(x))\leq S_{a-b-1}\phi_1(\sigma^{b+1}(x))+(a-b-2)C\leq (a-b-2)\Delta(I_1)+\Delta(I_2)-C\leq \Delta(I_2)-C,
$$
and therefore 
$$\phi_{m_1}(x)\leq\phi_{b+1}(x)+\phi_{a-b-1}(\sigma^{b+1}(x))+C\leq\phi_{b+1}(x)+\Delta(I_2).$$ On the other hand, $x^1$ and $x$ agree in the first $b+1$ coordinates, and the first $\widetilde{q}$ symbols of $\sigma^{b+1}(x^1)$ form the word $\widetilde{w}_{ba}$. The Bowen condition and the lower bound \eqref{phiq} obtained in the proof of Lemma \ref{exchange-lemma} give
$$
\phi_{\widetilde{m}_1}(x^1)\geq\phi_{b+1}(x^1)+\phi_{\widetilde{q}}(\sigma^{b+1}(x^1))-C\geq\phi_{b+1}(x)-\overline{V}-P_0 \left \lvert\min_{i\in\mathcal{A}_1}\inf \phi_1|_{[i]}-C\right \rvert-C,
$$
 here and below we use the convention $\phi_0:=0$, needed when the connecting word is empty. From  \eqref{defMF} with $\alpha(\calf)=0$,
$$
\phi_{\widetilde{m}_1}(x^1)-\phi_{m_1}(x)\geq-\Delta(I_2)-\overline{V}-P_0 \left \lvert\min_{i\in\mathcal{A}_1}\inf \phi_1|_{[i]}-C\right \rvert-C\geq 2C+\delta=\delta_2.
$$

The exchange algorithm can be repeated every time that  a word   with the same characteristics as $w$, which we call a rare word,  appears in $x$  (recall that this phenomenon occurs infinitely many times). Let $x^k$ be the point obtained after $k$ exchanges were made, let $m_k$ be the size of the prefix of $x$ finishing precisely after  the $k$-th appearance of a rare word, namely $w^{k}$, let $\widetilde{m}_k$ be the size of the corresponding prefix of $x^k$, so that $\sigma^{m_k}(x)=\sigma^{\widetilde{m}_k}(x^k)$. If $\widehat{m}_k$ denotes the size of the prefix of $x^{k-1}$ finishing precisely after $m_k$ (which has not been exchanged yet), then $\sigma^{\widehat{m}_{k}}(x^{k-1})=\sigma^{m_{k}}(x)$ and therefore $\widehat{m}_k-\widetilde{m}_{k-1}=m_k-m_{k-1}$. From this identity and two consecutive applications of \eqref{almost-additive} we have
$$
\phi_{\widehat{m}_k}(x^{k-1})-\phi_{m_k}(x)\geq\phi_{\widetilde{m}_{k-1}}(x^{k-1})-\phi_{m_{k-1}}(x)-2C.
$$
Since $x^{k-1}$ and $x^k$ differ only in one exchange step, we also get $\phi_{\widetilde{m}_k}(x^k)\geq\phi_{\widehat{m}_k}(x^{k-1})+\delta_2$. By using an inductive procedure,  we obtain,  after $N$ exchanges, the inequality
\begin{equation}\label{good0}
\phi_{m_N}(x)\leq \phi_{\widetilde{m}_N}(x^N)-N\delta.\end{equation}



We will prove later in Proposition \ref{AlmostAtkinson} that
\begin{equation}\label{lininfF}
    \liminf_{n \to \infty}{|\phi_n(x)|}\leq C,
\end{equation}
which guarantees the existence of  $\ell > m_{N}$ such that $\left|\phi_{\ell} (x)\right| \leq C+\frac{\delta}{2}$. Fix $m \leq \ell$ as the greatest integer satisfying $x_{m-1}<I_{1}$.  Since $x_{m_N}<I_1$, it is clear that $m > m_{N}$ and that the symbols $x_{m}, \ldots, x_{\ell-1}$ are greater than or equal to $I_{1}$. Notice that 
\begin{equation}\label{good1}
\phi_{m} (x)=\phi_{m_{N}}(x)+\phi_{m-m_{N}} \left(\sigma^{m_{N}}(x)\right) \pm C.
\end{equation}
Let $\widetilde{m}$ be  the position of $x_{m}$ in $x^{N}$ after  $N$ exchanges  (since $m>m_N$, the symbol $x_m$ has not been modified). In particular, $x^N_{\widetilde{m}-1}=x_{m-1}$. From the definition of $x^{N}$ we have $\sigma^{m_{N}}(x)=\sigma^{\widetilde{m}_{N}}\left(x^{N}\right)$, we also have that $\widetilde{m}-\widetilde{m}_{N}=m-m_{N}$. Therefore
\begin{equation}\label{good2}
\phi_{\widetilde{m}} \left(x^{N}\right)=\phi_{\widetilde{m}_{N}} \left(x^{N}\right)+\phi_{m-m_{N}} \left(\sigma^{m_{N}}(x)\right) \pm C.
\end{equation}

Combining \eqref{good0}, \eqref{good1} and \eqref{good2} we obtain
\begin{eqnarray}
\phi_{\widetilde{m}} \left(x^{N}\right)&\geq &\phi_{\widetilde{m}_{N}} \left(x^{N}\right)+\phi_{m-m_{N}} \left(\sigma^{m_{N}}(x)\right) - C\nonumber\\
&\geq& \phi_{m_N}(x)+N\delta+\phi_{m-m_N}\left(\sigma^{m_N}(x)\right) - C\nonumber\\
&\geq& \phi_m(x)+N\delta-2C.\label{needed}
\end{eqnarray}
 Let $z \in \Per(\sigma)$ be the periodic point given by the repetition of the word $x_{0}^{N} x_{1}^{N} \ldots x_{\widetilde{m}-1}^{N} u$, that is, the prefix of size $\widetilde{m}$ of $x^{N}$ concatenated with $u$, where $u$ is a word of length $q$  connecting $x_{m-1}\left(=x^N_{\widetilde{m}-1}\right)$ to $x_{0}$. Recall that $x_{m-1}<I_1$ and $x_0<I_1$. Hence $u$  contains only symbols of $\mathcal{A}_1$ and therefore $q\leq P_0$.  Notice that $z$ does not need to belong to $\Sigma_{A}(\mathcal{A}_2)$.  If $p=\widetilde{m}+q$ denotes the period of $z$, then
$$
\phi_q\left(\sigma^{\widetilde{m}}(z)\right) \geq S_q \phi_1 \left(\sigma^{\widetilde{m}}(z)\right) -qC\geq q\left(  \min_{i\in\mathcal{A}_1}\inf \phi_1|_{[i]}-C\right).
$$
Equation \eqref{needed} and the Bowen condition imply
\begin{eqnarray}
    \phi_p(z) &\geq& \phi_{\widetilde{m}}(z)+\phi_q (\sigma^{\widetilde{m}}(z))-C\nonumber\\
    & \geq & \phi_{\widetilde{m}}(x^N)-\overline{V}+\phi_q (\sigma^{\widetilde{m}}(z))-C\nonumber\\
    & \geq& \phi_m(x)+N\delta-\overline{V}+ q\left(  \min_{i\in\mathcal{A}_1}\inf \phi_1|_{[i]}-C\right)-3C \label{almostready0}.
\end{eqnarray}
The symbols $x_{m}, \ldots, x_{\ell-1}$ are greater than or equal to $I_{1}$. From the choice of $I_{1}$  in Remark \ref{remark3}, we have that $\Delta(I_1) < \alpha(\calf)-\varepsilon =-\varepsilon<0$. Hence
\begin{eqnarray*}
\phi_{\ell} (x) &\leq& \phi_{m}(x)+\phi_{\ell-m}(\sigma^{m}(x))+C\\
&\leq& \phi_m(x)+(S_{\ell-m}\phi_1(\sigma^{m}x)+(\ell-m)C)+C\\
&\leq& \phi_m(x)+(\ell-m)\Delta(I_1)+C\\
& \leq & \phi_m(x)+C,
\end{eqnarray*}
so
\begin{equation}\label{almostready}
\phi_{m} (x) \geq \phi_{\ell}(x)-C \geq -2C-\frac{\delta}{2} . 
\end{equation}
Recalling that $\beta(z) \geq \frac{\phi_{p}(z)}{p} -\frac{C}{p}$ for $z \in \Per_p(\sigma)$,  inserting \eqref{almostready} into \eqref{almostready0}, for $N$ large enough we get
\begin{equation}
    \beta(z) \geq \frac{\phi_p(z)}{p}-\frac{C}{p} \geq \frac{1}{p}\left( \left(N-\frac{1}{2}\right)\delta-\overline{V}+ q\left(  \min_{i\in\mathcal{A}_1}\inf \phi_1|_{[i]}-C\right)-6C\right)>0,
\end{equation}
contradicting  $\beta(z)\leq\alpha(\calf)=0$. Therefore $\nu\left(\Sigma_{A}(\mathcal{A}_2)\right)=1$ for every maximizing measure $\nu$. Notice that the above argument actually shows that $\nu([I])=0$ for every $I\geq I_2$, so every maximizing measure is supported on the set of points of $\Sigma_{A}(\mathcal{A}_2)$ whose symbols are all less than $I_2$. 

To conclude, we prove \eqref{lininfF} in the next proposition.
\begin{prop}\label{AlmostAtkinson}
    Let $\mu$ be an ergodic $\sigma$-invariant probability measure and let $\calf$ be an almost additive sequence such that $\phi_1 \in L^1(\mu)$ and $\lim_{n \to \infty}\frac{\phi_n(x)}{n}=0$  for $\mu$-a.e. $x \in \Sigma_A(\N_0)$. Then $\liminf_{n \to \infty}{|\phi_n(x)|}\leq C$ for $\mu$-a.e.$x$.
\end{prop}
\begin{proof}
We adapt the argument of Atkinson \cite{Atkinson76}. Let us fix $\eta>0$ and a measurable set $U$ with $\mu(U)>0$. For every $y \in U$, we define
$$
\mathcal{R}_{U,\eta}(y)=\sum_{m=1}^{\infty}\mathds{1}_{\{\sigma^m y  \in U\text{ and } |\phi_m(y)|<C+\eta \}}
$$
We claim that $\mathcal{R}_{U,\eta}(y)=\infty$ for a.e. $y \in U$, otherwise $\mu(\{y\in U\colon\mathcal{R}_{U,\eta}(y)<\infty\})>0$, so there exists $K \geq 1$ such that the measurable set
$$
E=\{ y \in U : \mathcal{R}_{U,\eta}(y) \leq K\}
$$
has strictly positive measure. Let $x$ be a point such that $\lim_{n \to \infty} \frac{1}{n}\phi_n(x)=0$ and $$\lim_{N \to \infty}\frac{1}{N}\sum_{j=0}^{N-1}\mathds{1}_{\{\sigma^j (x) \in E\}}\to\mu(E).$$ 
Fix $\theta>0$. By the ergodic theorem, the limit above is satisfied $\mu$-a.e. Since $\lim _{n \rightarrow \infty} \frac{1}{n} \phi_n(x)=0$, there exists  $N$ large enough such that

$$\max _{1 \leq n \leq N}\left|\phi_n(x)\right| \leq \theta N,$$ 
and 
$$
\frac{1}{N}\sum_{j=0}^{N-1}\mathds{1}_{\{\sigma^j (x) \in E\}} \geq \frac{1}{2}\mu(E),
$$
so
$$
M_N:=M_N(x)=\sum_{j=0}^{N-1}\mathds{1}_{\{\sigma^j (x) \in E\}} \geq \frac{N}{2}\mu(E).
$$
Let   $0\leq n_1<n_2<\cdots<n_{M_N}\leq N-1$ be the instants of occurrence where $\sigma^{n_k}(x) \in E$. We now split the interval $[-\theta N,\theta N]$ into $L_N :=\left\lceil\frac{2\theta N}{\eta}\right\rceil+1 \leq \frac{2 \theta N}{\eta}+2$ disjoint sub-intervals of length $h<\eta$, that is 

$$[-\theta N,\theta N]=\bigcup_{i=0}^{L_{N}-2}[-\theta N+ih, -\theta N+(i+1)h)\cup[\theta N-h,\theta N], \quad \quad h=\frac{2 \theta N}{L_N}<\eta.$$


If $c_i$ counts the number of indices $k$ such that $\phi_{n_k}(x)$ belongs to the $i$-th sub-interval, clearly $\sum_{i=0}^{L_N-1}c_i=M_N$, and, by the Cauchy--Schwarz inequality, the number of different pairs $(j,k)$, $j<k$, such that $\phi_{n_j}(x)$ and $\phi_{n_k}(x)$ belong to the same sub-interval is at least 
$$\sum_{i=0}^{L_N-1}\frac{c_i(c_i-1)}{2}=\frac{1}{2}\sum_{i=0}^{L_N-1}c_i^2-\frac{1}{2}\sum_{i=0}^{L_N-1}c_i\geq \frac{M_N^2}{2L_N}-\frac{M_N}{2}.$$
On the other hand, if $(j,k)$ is such a pair,  if $y=\sigma^{n_j}(x)\in E$ then $m=n_k-n_j\geq 1$, satisfies $\sigma^m y=\sigma^{n_k}x\in E\subset U$. From  almost additivity 
$$
  |\phi_m(y)|\le|\phi_{n_k}(x)-\phi_{n_j}(x)|+C<\eta+C.
$$
Keeping $j$ fixed, since $y=\sigma^{n_j}x\in E$ satisfies $\mathcal{R}_{U,\eta}(y)\leq K$, there are at most $K$ indices $k>j$ satisfying the above inequality. Therefore, the number of such pairs is at most $KM_N$, and consequently
$$
\frac{M_N^2}{2 L_N}-\frac{M_N}{2} \leq M_N K \Longrightarrow M_N\leq (2K+1)\left( \frac{2 \theta N}{\eta}+2\right).
$$
Since $\frac{N}{2}\mu(E)\leq M_N$, we now get 
$$
\frac{N}{2}\mu(E) \leq  (2K+1)\left( \frac{2 \theta N}{\eta}+2\right)\Longrightarrow \mu(E) \leq (2K+1)\left( \frac{4 \theta }{\eta}+\frac{4}{N}\right).
$$
By letting $N \to \infty$ we get $\mu(E) \leq (2K+1)\frac{4 \theta }{\eta}$. Since $\theta>0$ is arbitrary, by taking $\theta \to 0^+$, we conclude $\mu(E)=0$, which is a contradiction.  Hence  $\mathcal{R}_{U,\eta}(y)=\infty$ for $\mu$-a.e. $y\in U$, for every measurable set $U$ with $\mu(U)>0$ and every $\eta>0$. The proof finishes by noticing that
$$
\mu \left ( y : \liminf_{n \to \infty}{|\phi_n(y)|}\leq C\right) = \mu \left( \bigcap_{k \geq 1} \left \{  y : \mathcal{R}_{\Sigma_A(\N_0), \frac{1}{k}}(y)=\infty\right \}\right)=1.
$$

\end{proof}


\section{Examples}\label{Examples:sec}

Let $\mathbb N=\{1,2,\ldots\}$ and consider the transition
matrix $A$ given by
\[
A(i,j)=
\begin{cases}
1, & i=1 \text{ or } (i\ge2 \text{ and } j=i-1),\\
0, & \text{otherwise}.
\end{cases}
\]
The countable Markov shift $\Sigma_A(\N)$ determined
by $A$ is known as the {\it renewal shift} and is
topologically transitive, but it does not satisfy the BIP property. Fix $k\ge1$,  $t>(k-1)/2$,  and let
\[
\lambda_i=
\begin{cases}
2^{-(k-i)}, & 1\le i\le k,\\
2^{-t(i-k)}, & i>k.
\end{cases}
\]
Following the class of almost-additive sequences studied
by Iommi and Yayama \cite[Example 1]{iomi},
let $(c_n)_{n\ge1}$ be a sequence of positive real numbers
such that $(\log c_n)_{n\ge1}$ is almost-additive with
constant $C\ge0$. Define
$\mathcal F=(\phi_n)_{n\ge1}$ by
\begin{equation}\label{Frenewal}
\phi_n(x)=
\log c_n+\sum_{j=0}^{n-1}\log\lambda_{x_j},
\qquad x\in\Sigma_A(\N).
\end{equation}
By construction, the sequence $\mathcal F$ is almost-additive
with constant $C$, satisfies the Bowen condition with $\overline{V}=0$,
and $\phi_1$ is bounded from above and coercive. Set
\[
\phi(x)=\log\lambda_{x_0},
\qquad
L=\log c_1,
\qquad
\ell=\lim_{n\to\infty}\frac{\log c_n}{n}.
\]
The existence and finiteness of $\ell$ follow from
the almost-additivity of $(\log c_n)$ and Fekete's lemma. Since
$\phi_n=\log c_n+S_n\phi$, for every $\mu\in\mathcal M_{\sigma}(\Sigma_A(\N))$ we have
\begin{equation}\label{eq:renewal-functional}
\mathcal F_*(\mu)=\ell+\int\phi\,d\mu.
\end{equation}
For each $j\ge1$, let
\[
x^{(j)}=(j,j-1,\ldots,2,1)_{\mathrm{per}}
\]
be a periodic point, and denote by
\[
\mu_j=\frac1j\sum_{r=0}^{j-1}
\delta_{\sigma^r(x^{(j)})}
\]
the invariant probability measure supported on its orbit.


\begin{Lema}
There exists $t_0>0$ such that, for every $t>t_0$, 
the finite alphabets $\mathcal A_1$ and $\mathcal A_2$
constructed  following Remark \ref{remark3}, can be chosen so that
\[
\mathcal A_1=\mathcal A_2=\{1,\ldots,k\}.
\]
\end{Lema}
\begin{proof}
Let
\[
b=\ell-\frac{k-1}{2}\log2,
\qquad
R=\max\{|b|,|\ell|\}.
\]
Since $\phi\le0$, it follows from
\eqref{eq:renewal-functional} that
$\alpha(\mathcal F)\le\ell$.
On the other hand, evaluating at $\mu_k$ gives
\[
\alpha(\mathcal F)
\ge\mathcal F_*(\mu_k)
=\ell+\frac1k\sum_{i=1}^k\log\lambda_i= \ell-\frac{\log 2}{k}\sum_{i=0}^{k-1} i =b.
\]
Consequently,
\[
b\le\alpha(\mathcal F)\le\ell,
\qquad
|\alpha(\mathcal F)|\le R.
\]

For $j>k$, the value of $\Delta(j)$ defined in \eqref{Delta_j}
satisfies
\begin{equation}\label{eq:renewal-delta}
\Delta(j)=L+C-t(j-k)\log2.
\end{equation}
Fix $\varepsilon>0$. If
\begin{equation}\label{cond1t}
t>\frac{L+C-b+\varepsilon}{\log2},
\end{equation}
 taking $j=k+1$ in
\eqref{eq:renewal-delta}, we obtain
\[
\Delta(k+1)<b-\varepsilon
\le\alpha(\mathcal F)-\varepsilon.
\]
Thus, we may choose $I_1=k+1$.
Since the renewal shift restricted to
$\{1,\ldots,k\}$ is topologically transitive
and no additional symbols are needed
for minimal connecting words 
\[
\mathcal A_1=\{1,\ldots,k\},
\qquad P_0=k-1.
\]
To construct the second alphabet, we estimate the constant
$M_{\mathcal F}$ defined in \eqref{defMF}. Fix $\delta>0$.
Since
\[
m_1:=
\min_{i\in\mathcal A_1}\inf_{x\in[i]}\phi_1(x)
=L-(k-1)\log2,
\]
we obtain
\[
M_{\mathcal F}
=\min\Big\{
-(k-2)|\alpha(\mathcal F)|
-(k-1)|m_1-C|-3C-\delta,\,
\alpha(\mathcal F)-\varepsilon-2C-\delta
\Big\}.
\]
Using the previous bounds, we have
$M_{\mathcal F}\ge M_0$, where
\[
M_0=\min\Big\{
-\max\{k-2,0\}R
-(k-1)|L-(k-1)\log2-C|-3C-\delta,\,
b-\varepsilon-2C-\delta
\Big\}.
\]
Notice that $M_0$ is independent of $t$.
To determine $I_2$, we again use
\eqref{eq:renewal-delta}. If
\begin{equation}\label{cond2t}
t>\frac{L+C-M_0}{\log2},
\end{equation}
then
\[
\Delta(k+1)<M_0\le M_{\mathcal F}.
\]
By condition \eqref{Delta_I2}, we may choose $I_2=k+1$.
Since the renewal shift restricted to
$\{1,\ldots,k\}$ is already topologically transitive,
no additional symbols are needed in this second
construction. Thus,
\[
\mathcal A_2=\{1,\ldots,k\}.
\]

Finally, taking
\[
t_0=
\max\left\{
\frac{k-1}{2},
\frac{L+C-b+\varepsilon}{\log2},
\frac{L+C-M_0}{\log2},
0
\right\}+1,
\]
both conditions hold simultaneously for every $t>t_0$.
Consequently,
\[
\mathcal A_1=\mathcal A_2=\{1,\ldots,k\},
\]
which completes the proof.
\end{proof}

\begin{Lema}
The almost-additive sequence $\mathcal F$ admits a unique
maximizing measure, given by
\[
\mu_k=\frac1k\sum_{r=0}^{k-1}
\delta_{\sigma^r(x^{(k)})}.
\]
Moreover,
\begin{equation}\label{eq:renewal-beta}
\alpha(\mathcal F)
=\ell-\frac{k-1}{2}\log2.
\end{equation}
\end{Lema}

\begin{proof}
Define
\[
h(i)=
\begin{cases}
k-i, & 1\le i\le k,\\
t(i-k), & i>k.
\end{cases}
\]
Since $\phi(x)=-h(x_0)\log2$, we have
\[
\mathcal F_*(\mu_j)=\ell-d_j\log2,
\qquad
d_j=\frac1j\sum_{i=1}^j h(i).
\]
Thus, maximizing $\mathcal F_*(\mu_j)$ over the periodic
measures $\mu_j$ amounts to minimizing $d_j$.
We show that this minimum is attained uniquely at $j=k$.
Indeed, for $1\le j\le k$,
\[
d_j=k-\frac{j+1}{2}
\ge\frac{k-1}{2}=d_k,
\]
with equality only when $j=k$.
On the other hand, if $j=k+s$ with $s\ge1$, then
\[
d_{k+s}
=\frac{k(k-1)+ts(s+1)}{2(k+s)},
\]
and hence
\[
d_{k+s}-d_k
=\frac{s[t(s+1)-(k-1)]}{2(k+s)}>0,
\]
since $t>(k-1)/2$.

We next establish that $\mu_k$ maximizes $\mathcal F_*$
among all $\sigma$-invariant probability measures.
For any such measure $\mu\in\mathcal M_{\sigma}(\Sigma_A)$, let
$p_i=\mu([i])$ and $q_j=\mu([1,j])$.
By invariance and the structure of the renewal shift,
\[
p_i=\sum_{j\ge i}q_j,
\qquad
\sum_{j\ge1}jq_j=\sum_{i\ge1}p_i=1.
\]
Thus, Tonelli's theorem gives
\[
\int h(x_0)\,d\mu
=\sum_{j\ge1}q_j\sum_{i=1}^j h(i)
=\sum_{j\ge1}jq_jd_j
\ge d_k.
\]
Since $d_j>d_k$ whenever $j\ne k$, equality holds
if and only if $q_j=0$ for all $j\ne k$.
In this case, $q_k=1/k$, and the transition
structure and invariance imply $\mu=\mu_k$.
It follows from \eqref{eq:renewal-functional} that
$\mu_k$ is the unique maximizing measure and
\[
\alpha(\mathcal F)
=\ell-d_k\log2
=\ell-\frac{k-1}{2}\log2.
\]

Finally,
\[
\operatorname{supp}(\mu_k)
=\operatorname{Orb}(x^{(k)})
\subset K_k,
\qquad
K_k:=\Sigma_A\cap\{1,\ldots,k\}^{\mathbb N}.
\]
Since the orbit of $x^{(k)}$ contains the symbol $k$,
the set $K_k$ is the smallest subshift defined
by an initial alphabet containing the support
of the unique maximizing measure.
\end{proof}

The potential $\widetilde\phi=\phi+\ell$ is coercive
and satisfies the Bowen property. Moreover,
$\widetilde\phi\in\mathscr R(\mathcal F)$  defined in equation \eqref{claseR}, since
\[ \lim_{n \to \infty}
\frac1n\|\phi_n-S_n\widetilde\phi\|_\infty
=\lim_{n \to \infty}\left|\frac{\log c_n}{n}-\ell\right|
= 0.
\]
Thus, $\widetilde\phi$ is an explicit additive
representative of $\mathcal F$, with
$\alpha(\widetilde\phi)=\alpha(\mathcal F)$
and unique maximizing measure $\mu_k$.

The following example shows that $\mathscr R(\mathcal F)$ also contains a coercive potential that does not satisfy
the Bowen condition. Nevertheless, the existence and
localization of its maximizing measures follow from
Theorem~\ref{teo-principal}, since this potential
belongs to $\mathscr R(\mathcal F)$.

\begin{exam}\label{ejem1}
Consider the renewal shift and the almost-additive
sequence $\mathcal F$ introduced in \eqref{Frenewal}. Let
$q(x)=\mathbf{1}_{\{x_0=1\}}$ and define
\[
g(x)=\widetilde\phi(x)
+\sum_{j=1}^{\infty}
\frac{q(x)-q(\sigma^j (x))}{j(j+1)}.
\]
Then $g$ is continuous and coercive, does not satisfy
the Bowen condition, and belongs to $\mathscr R(\mathcal F)$.
\end{exam}

Indeed, write $g=\widetilde\phi+h$, where
\[
h(x)=\sum_{j=1}^{\infty}
\frac{q(x)-q(\sigma^j( x))}{j(j+1)}.
\]
Since the series converges uniformly, $h$ is
continuous and bounded. Hence, $g$ is continuous
and coercive.

To show that $g$ does not satisfy the Bowen condition,
consider, for each $n\geq2$,
\[
x=(1,1,\ldots),\qquad
y^{(n)}=(\underbrace{1,\ldots,1}_{n},
n,n-1,\ldots,2,1,1,\ldots).
\]
These points belong to the same $n$-cylinder, and
$S_n\widetilde\phi(x)=S_n\widetilde\phi(y^{(n)})$.
Moreover, $S_nh(x)=0$ and
\[
S_nh(y^{(n)})\geq
\sum_{j=1}^{n-1}\frac1{j+1}=H_n-1,
\]
where $H_n=\sum_{j=1}^n j^{-1}$. Hence, $\operatorname{Var}_n(S_ng)\geq H_n-1\rightarrow\infty,$ which proves the claim. Finally, since
\[
\|S_nh\|_\infty
\leq\sum_{j=1}^{\infty}
\frac{\min\{n,j\}}{j(j+1)}
=H_n,
\]
we obtain
\[
\frac1n\|\phi_n-S_ng\|_\infty
\leq
\left|\frac{\log c_n}{n}-\ell\right|
+\frac{H_n}{n}
\longrightarrow0.
\]
Thus, $g\in\mathscr R(\mathcal F)$.

\begin{obs}
The preceding construction suggests a converse approach.
Let $f\in C(\Sigma_A(\N_0))$ be a coercive potential admitting
a decomposition $f=u+h$, where $u$ is a coercive
Bowen potential and $h\in C_b(\Sigma_A(\N_0))$ satisfies
\[
\lim_{n\to\infty}\frac1n\|S_nh\|_\infty=0.
\]
Then, defining the family \(\mathcal F=(\phi_n)_{n\geq1}\) by \(\phi_n:=S_nu\) for every \(n\geq1\), we have
\[
\frac1n\|S_nf-\phi_n\|_\infty
=\frac1n\|S_nh\|_\infty\longrightarrow0.
\]
Thus, $f\in\mathscr R(\mathcal F)$, and the existence
and localization of its maximizing measures follow
from Theorem~\ref{teo-principal}.
\end{obs}

\section*{Declaration of generative AI use}


The idea behind the proof of the version of Atkinson’s Lemma for almost additive sequences arose in an interaction with Claude Opus (Anthropic). The construction of the perturbed potential in Example \ref{ejem1} was assisted by ChatGPT (OpenAI), following the authors’ mathematical guidelines. The authors verified the arguments, completed the proofs, and take full responsibility for the content of this article.
\section*{Acknowledgments}
\addcontentsline{toc}{section}{Acknowledgments}
 JLC acknowledges the partial support of  N\'ucleo Análisis Causal Empírico UCN-VRDIT 096-2022. 

\bibliography{referencias}
\bibliographystyle{acm}

\end{document}